\documentclass[12pt,reqno]{amsart}
\usepackage[margin=.88in]{geometry}
\usepackage{amssymb}
\newtheorem{lemma}{Lemma}[section]
\newtheorem{main}{Theorem}

\title[A quadratic bound for Fitting height]{A quadratic bound for the Fitting height of groups admitting fixed-point-free nilpotent automorphism groups}
\author{Alexandre Turull}
\address{Department of Mathematics, University of Florida, Gainesville, FL, USA}
\email{turull@ufl.edu}
\author{Yong Yang}
\address{Department of Mathematics, Texas State University, 601 University Drive, San Marcos, TX 78666, USA}
\email{yang@txstate.edu}
\date{}
\begin{document}
\begin{abstract}
Let a finite nilpotent group $A$ act on a finite group $G$ with $C_G(A)=1$. We obtain the bound $h(G)\le 3\Omega(|A|)^2$ for the Fitting height of $G$, where $\Omega$ counts prime divisors with multiplicities. The estimate is linear in $\Omega(|A|)$ when the number of common prime divisors of $|A|$ and $|G|$ is bounded. As a consequence, if $H$ is a Carter subgroup of a finite soluble group $G$ and $r=\Omega(|H|)$, then $h(G)\le r^3+(r^2+3r)/2$. This cubic estimate improves the exponential bound of Dade and answers the polynomial part of Problem 18.102 of the Kourovka Notebook.
\end{abstract}
\maketitle
\section*{Introduction}
All groups are finite. For a positive integer $d$, let $\Omega(d)$ denote the number of prime divisors of $d$, counted with multiplicity. For a soluble group $G$, write $h(G)$ for its Fitting height, with $h(1)=0$. For any group $G$, let $\pi(G)$ denote the set of primes dividing its order. A Carter subgroup is a nilpotent self-normalizing subgroup. Carter subgroups exist and are conjugate in soluble groups \cite{Carter}.

In 1964, Thompson \cite[p.~267]{Th} conjectured that the Fitting height of a soluble group $G$ is bounded by a function of the composition length $r=\Omega(|H|)$ of a Carter subgroup $H$ of $G$, without specifying the growth of that function. In 1969, Dade \cite[Theorem 8.5]{Dade} proved Thompson's conjecture by establishing the exponential bound
\[
 h(G)\le 10(2^r-1)-4r.
\]
Dade \cite[(0.2), p.~449]{Dade} conjectured further that $h(G)\le Kr$ for some absolute constant $K$. In Problem 18.102 of the Kourovka Notebook (18th issue, 2014; see \cite{KN} for the 21st edition), Turull communicates Dade's question whether, for arbitrary Carter subgroups, there is a linear or at least a polynomial function $f$ such that $h(G)\le f(r)$. Dade also proved \cite[Theorem 8.4]{Dade} that if $H$ has a normal complement $N$ in $G$, then
\[
 h(N)\le 5(2^r-1).
\]

A related conjecture concerns a nilpotent group $A$ acting on a group $G$ with $C_G(A)=1$. By the theorem of Belyaev and Hartley \cite[Theorem 0.11]{BHsol} (see also \cite[Theorem 2.1]{KS}), the group $G$ is soluble. This is the only use of the classification of finite simple groups in our proof. Moreover $A$ is a Carter subgroup of $G\rtimes A$, so Dade's estimate for a normal complement applies. In this fixed-point-free setting a stronger conjecture is
\[
 h(G)\le \Omega(|A|).
\]
The nilpotency hypothesis is essential in the noncoprime setting. Bell and Hartley \cite{BellH} showed that any nonnilpotent group $A$ admits fixed-point-free actions on soluble groups of arbitrarily large Fitting height.

Several special cases of the conjecture are known. In 1984, Turull \cite[Corollary 3.2]{T} established the estimate $h(G)\le 2\Omega(|A|)$ when the action is coprime and both groups are soluble. In 1995, he obtained a linear bound $h(G)\le 5\Omega(|A|)$ for abelian groups $A$ of squarefree exponent without the coprimeness condition \cite[Theorem 3.4]{T95}. Ercan and G\"ulo\u glu \cite[Theorem A]{EG08} proved the conjectured bound when $G$ has odd order and $A$ is abelian of squarefree exponent coprime to $6$. In 2017, Jabara \cite[Theorem 1.1 and Corollary 1.2]{J} showed that if $A$ is cyclic and $w=|\pi(A)|\ge2$, then
\[
 h(G)<(7w-9)\Omega(|A|),
\]
and in particular obtained the general quadratic bound $h(G)<7\Omega(|A|)^2$ for cyclic $A$. In 2024, Ercan and G\"ulo\u glu \cite{EG24} proposed the bound $h(G)\le 2\Omega(|A|)$ for cyclic $A$ when $G$ has odd order. Their subsequent corrigendum \cite{EG25} identifies a gap in the proof, leaving that result open. For coprime actions, the recent preprint \cite{TY} gives a proof of the conjectured estimate. Our argument is independent of that proof.

We obtain a quadratic bound for arbitrary nilpotent operator groups, without restrictions on the primes dividing the two orders. The resulting cubic bound for arbitrary Carter subgroups (Theorem~\ref{carter}) answers the polynomial part of Problem 18.102. Dade's linear conjecture for Carter subgroups remains open, as does the linear-bound problem for arbitrary fixed-point-free nilpotent actions.

Throughout, let $A$ be a nilpotent group acting on a group $G$ with $C_G(A)=1$. For any set of primes $\pi$, let $A_\pi$ denote the corresponding Hall subgroup of $A$ (with $A_p=A_{\{p\}}$), and $A_{\pi'}$ its complement. Write
\[
 n_p=\log_p|A_p|,\qquad n=\Omega(|A|)=\sum_p n_p,\qquad
 m=|\pi(A)\cap\pi(G)|.
\]
Our main result is the following.

\begin{main}\label{main}
We have $h(G)\le3n^2$. In fact, $h(G)\le3n^2-2n+1$ for $n\ge1$. Moreover, $h(G)\le 2n$ if $m\le1$, and if $m\ge2$ then
\[
 h(G)\le 3mn-2m+1+4n_3.
\]
The term $4n_3$ may be omitted unless both $2$ and $3$ divide both orders and $n_2\ge2$.
\end{main}

The main step is a linear estimate when only two primes are involved, depending on just one Sylow subgroup of $A$. Related bounds for $p$-length under fixed-point-free action on $p'$-sections were obtained by Hartley and Rae \cite[Theorems 1 and 2]{HR} and Espuelas \cite[Theorem 2.1]{Esp}. The latter result is used in Jabara's two-prime argument \cite[Lemma 2.10]{J}.

\begin{main}\label{two}
Suppose that $G$ and $A$ are $\{p,q\}$-groups for distinct primes $p,q$, with $p$ odd. Then
\[
 h(G)\le
 \begin{cases}
 2n_p+1 & \text{if }(p,q)\ne(3,2),\\
 6n_3+1 & \text{if }(p,q)=(3,2).
 \end{cases}
\]
If $q=2$ and $n_2=1$, then $h(G)\le3$.
\end{main}

Theorem~\ref{main} yields the following bound for Carter subgroups.

\begin{main}\label{carter}
Let $H$ be a Carter subgroup of a soluble group $G$ and $r=\Omega(|H|)$. Then
\[
 h(G)\le r^3+\frac{r^2+3r}{2}.
\]
\end{main}

We develop the classical method of irreducible towers \cite{T} and the comparison of vector stabilizers used in \cite{TY}. Here we construct the invariant tower without coprimeness and prove the modular rank estimates, affine stabilizer comparisons and descent between levels directly. In the two-prime case the Sylow subgroup of operators acts in its own characteristic on alternate levels. The primes $2,3$ require a separate argument, since $C_3\wr C_3$ has no regular orbit on $\mathbb F_4^3$. Indeed, the base group acts by independent nonzero scalar multipliers and the top group cycles the three coordinates. A vector with a zero coordinate is fixed by a nontrivial base element, while a vector with all coordinates nonzero is taken by a base element to $(1,1,1)$, which the top group fixes.

The final reduction uses the Hall subgroup inequality \cite[Proposition 3.1]{BJ}, as in Jabara's cyclic case \cite[Theorem 1.1]{J}, and the relative coprime estimate of \cite{T}. The factor $2$ in the bound for $m\le1$ comes from the latter estimate; a corresponding sharp relative coprime estimate would remove this factor by the same reduction.

\section{The invariant tower}\label{sec:tower}

We construct invariant sections in the spirit of the irreducible towers introduced in \cite{T}, without assuming that $A$ acts coprimely. For any group $B$ acting on a set, we write $B_v$ for the stabilizer of an element $v$. For a subset, the stabilizer is setwise and the centralizer is pointwise.

First we show that the fixed-point hypothesis passes to invariant sections. For an invariant subgroup $H$, the subgroup $A$ is a Carter subgroup of $H\rtimes A$, since $N_H(A)=C_H(A)=1$. Its image modulo an invariant normal subgroup $N$ of $H$ is again self-normalizing. Indeed an element normalizing $NA$ conjugates $A$ to a Carter subgroup of $NA$, so Carter conjugacy in $NA$ shows that the element lies in $NA$. If $V$ is an invariant elementary abelian $p$-section, then $C_V(A_{p'})=0$: otherwise the $p$-group $A_p$ would have a nonzero fixed vector on this space. The same holds on the dual by semisimplicity for $A_{p'}$.

If an invariant section $U$ has an invariant normal Hall $p$-subgroup $D$, then it has a unique $A_{p'}$-invariant complement to $D$. Indeed, a Hall $p'$-subgroup of $U\rtimes A_{p'}$ containing $A_{p'}$ meets $U$ in such a complement. Any two of these Hall subgroups are conjugate by $d\in D$ by Schur--Zassenhaus. Their intersections with $DA_{p'}$ are both $A_{p'}$, so $d$ centralizes $A_{p'}$. But $C_D(A_{p'})=1$ by orbit counting for $A_p$, since $C_D(A)=1$. Uniqueness makes the complement $A$-invariant.

It follows by induction on $|G|$ that $G$ has an $A$-invariant Hall subgroup for every set of primes. For the induction, pass to the quotient by a minimal nontrivial $A$-invariant normal subgroup of $G$, which is elementary abelian. If its prime belongs to the prescribed set, take the full preimage of the Hall subgroup in the quotient. Otherwise choose an invariant complement in that preimage.

For a set of primes $\pi$, write $O_\pi(G)$ for the largest normal $\pi$-subgroup. Write $F_j(G)$ for the upper Fitting series, with $F_0(G)=1$.

Before constructing the tower, we prove the last assertion of Theorem~\ref{two}. Suppose that $G$ and $A$ are $\{2,p\}$-groups with $p$ odd and $|A_2|=2$. Choose an $A$-invariant Sylow $p$-subgroup $P$ of $G$. The $p$-group $A_p$ acts fixed-point-freely on $C_P(A_2)$, so $C_P(A_2)=1$ by orbit counting. The nonidentity element of $A_2$ acts on $P$ by inversion: for a fixed-point-free involution $\alpha$, the map $x\mapsto x^{-1}x^\alpha$ is bijective and every element of its image is inverted by $\alpha$. Thus $P$ is abelian. Write $\overline G=G/O_{p'}(G)$ and let $\overline P$ be the image of $P$. Since $O_{p'}(\overline G)=1$, we have $F(\overline G)\le\overline P$. As $\overline P$ is abelian, the self-centralizing property of the Fitting subgroup \cite[5.4.4(ii)]{Rob} gives $\overline P\le C_{\overline G}(F(\overline G))\le F(\overline G)$. Hence $\overline P=F(\overline G)$ and $\overline G/\overline P$ is a $2$-group. Together with the normal $2$-subgroup $O_{p'}(G)$, this gives $h(G)\le3$. This extends the cyclic case in \cite[Lemma 2.11]{J}.

We now construct an invariant tower of length $h=h(G)$, assuming $G\ne1$.

Write $G_i=G/F_{h-i}(G)$ for $1\le i\le h$. We construct inductively $A$-invariant sections $P_j=S_j/T_j$ of $G_i$ for $1\le j\le i$, with $T_i=1$, $P_i\le F(G_i)$, each $P_j$ a nontrivial $p_j$-group, and $S_j$ normalizing $S_k,T_k$ for $j<k\le i$. For $i=1$ choose an irreducible $A$-submodule $P_1$ of the elements of order dividing $p_1$ in the center of a nontrivial Sylow $p_1$-subgroup of $G_1$.

Suppose $i<h$. Write $Y=G_{i+1}$, $F=F(Y)$ and let $f:Y\to G_i=Y/F$ be the natural map. Write $s=p_i$, $R=O_{s'}(F)$ and $M/F=O_s(Y/F)$. Since $C_M(R)\cap F=O_s(F)\times Z(R)$, the group $C_M(R)$ has central Hall $s'$-subgroup $Z(R)$ and is nilpotent. By normality it is contained in $F$. A nonidentity element of $P_i$ has an $s$-element lift to $M$ which cannot centralize $R$. Hence for some $p\ne s$ it acts nontrivially on $D/\Phi(D)$, where $D=O_p(F)$, by the Frattini automorphism theorem. The action on this quotient factors through $Y/F$.

Write $K=O_{p'}(F)$. In $Y/K$ the inverse image of $P_i$ has normal Hall subgroup $DK/K$, with an $A$-invariant complement $Q$ by the preceding complement argument. Let $N$ be the inverse image in $Y$ of $N_{Y/K}(Q)$. By conjugacy of complements,
\[
 f(N)=N_{G_i}(P_i).
\]
All earlier subgroups $S_j,T_j$ lie in this normalizer. For each $j<i$ replace them by their inverse images under $f|_N$. The induced isomorphisms of sections preserve the actions of $A$ and of the earlier subgroups by conjugation. Replace $S_i$ by the preimage of $Q$ in $Y$ and $T_i$ by $K$; now $S_i/T_i\simeq P_i$ under $f$, equivariantly for $A$ and the lifted normalizer. The new subgroups still satisfy the normalization conditions. Since $K$ centralizes $D$, the action of $S_i$ on $D$ factors through $Q$.

Choose $P=P_{i+1}\le D$ minimal among subgroups normalized by $A,S_1,\ldots,S_i$ and acted on nontrivially by $Q$. Coprimeness between $Q$ and $P$ gives $[P,Q,Q]=[P,Q]$, so minimality gives $[P,Q]=P$. Every proper invariant subgroup, in particular $\Phi(P)$, is centralized by $Q$. Complete reducibility gives $C_{P/\Phi(P)}(Q)=0$. Minimality of $P$ now implies irreducibility under the indicated operators.

The three subgroups lemma applied to $P,Q,\Phi(P)$ gives $[P,\Phi(P)]=1$. Thus $[x,y]^p=[x^p,y]=1$ in $P$. For $X=P/P'$ the subgroup $X^p$ is both centralized by $Q$ and equal to $[X^p,Q]$, so $X^p=1$ and $\Phi(P)=P'$. Irreducibility implies $Z(P)=P$ or $Z(P)=\Phi(P)$. For odd $p$ the power map $x\mapsto x^p$ is a homomorphism into $\Phi(P)$ by the class-two formula and vanishes since $[P,Q]=P$. For $p=2$ the exponent divides four. Set $S_{i+1}=P$ and $T_{i+1}=1$ and continue to $G_h=G$.

For the resulting tower in $G$ write $J_i=S_1\cdots S_{i-1}$, with $J_1=1$, and $W_i=P_i/\Phi(P_i)$. Each $P_i$ is a nontrivial $A$-invariant $p_i$-section, with $p_i\ne p_{i+1}$, and $P_1$ is elementary abelian. Earlier subgroups normalize later sections, $T_i$ centralizes $P_{i+1}$, and $W_i$ is irreducible under $J_i\rtimes A$. Moreover,
\[
 C_{W_{i+1}}(P_i)=0,\qquad [P_i,\Phi(P_{i+1})]=1.
\]
A level $i$ with $p_i=q$ is called a $q$-level. A \emph{tower $p$-group} $P$ is either elementary abelian or has elementary abelian $P'=Z(P)=\Phi(P)$, with exponent dividing $p$ for odd $p$ and four for $p=2$.

Write $P=P_i$, $p=p_i$. By an \emph{absolute $P$-type} we mean an equivalence class of irreducible representations over a splitting field of characteristic different from $p$. A type occurs in a vector if its isotypic projection is nonzero. All the absolute $P_i$-types on $W_{i+1}^*$ are nontrivial. Linear types are identified with functionals on $W_i$ by fixing a primitive $p$-th root of unity. For a type $\rho$ of $P$, let $Z_\rho$ be the subgroup acting by scalars and write
\[
 F_\rho=P/Z_\rho\simeq (P/\ker\rho)/Z(P/\ker\rho).
\]
If $\rho$ is nonlinear, its character on $P'$, written additively as $\mu$, defines the alternating form $\mu([x,y])$ on $W_i$, whose radical is $Z_\rho/P'$. Thus $F_\rho$ is symplectic and we identify it, via the form, with the annihilator of the radical in $W_i^*$. These identifications are equivariant for the stabilizer of $\rho$. When $i>1$, $P_{i-1}$ acts symplectically on this space because it centralizes $P'$.

We will need one more consequence of the construction. If $i>1$, $p_{i-1}=p_{i+1}=q\ne p_i=p$, then $S_{i-1}$ induces a $p'$-group on the pair of spaces $W_i^*,W_{i+1}^*$. Indeed, at stage $i$ it is a $p'$-group, since $T_{i-1}=O_{p'}(F(G_i))$ and $P_{i-1}$ is a $q$-group. When lifted to stage $i+1$, the kernel of $f|_N$ acts trivially on $W_i^*$ and induces a $q$-group on $W_{i+1}^*$, since its Hall $q'$-subgroup centralizes $P_{i+1}\le O_q(F(G_{i+1}))$. Subsequent lifts preserve both actions.

For a group $D$ acting on $R$ and an absolute irreducible type $\rho$ of $R$, we use $D_\rho$ for the stabilizer of its equivalence class and define
\[
 C_D[\rho]=\{b\in D:[R,b]\le\ker\rho\}.
\]
This is the kernel of the action of $D_\rho$ on $R/\ker\rho$. For linear $\rho$ it is $D_\rho$.

\section{Rank and stabilizer estimates}\label{sec:estimates}

We bound stabilizer orders in a modular action using the kernel on an irreducible constituent. Let $p\ne q$ be primes, with $p$ odd, and let $B$ be a $p$-group acting on a $q$-group $R$ of class at most two with $R/Z(R)$ elementary abelian, and compatibly on an $\mathbb F_pR$-module $V$. Choose one absolute $R$-type $\lambda$ in $V$ and write
\[
 C=C_B[\lambda],\qquad
 l=[B:B_\lambda],\qquad T=B_\lambda/C,\qquad e=\lambda(1).
\]
For $b\in B$ let $t(b)$ count the types in the orbit of $\lambda$ on whose group image $b$ acts trivially. These types are indexed by the cosets of $B_\lambda$ in $B$; their group-image kernels are the corresponding conjugates of $C$, which need not be normal in $B$. If $C_0$ is the core of $C$ in $B$, then $t(b)=l$ precisely when $b\in C_0$, and $\sum_{b\in B}t(b)=l|C|$. Write $r(b)=\operatorname{rank}_V(b-1)$; ranks throughout are taken over the field of the module. All sums restricted by a condition on $t(b)$ run over elements $b\in B$.

\medskip\noindent
\textbf{Rank estimate.} We will show that $r(b)\ge e(l-t(b))/2$. If $(p,q)\ne(3,2)$ or $T=1$, we will also obtain
\[
 \frac{1}{|C|}\sum_{t(b)=0}p^{-r(b)/2}<1,
 \qquad
 \frac{1}{|C|}\sum_{t(b)=0}p^{-r(b)}<1/3. \tag{1}
\]
For linear $\lambda$ we have $T=1$. Otherwise, for $R_0=R/\ker\lambda$, its center is scalar and $R_0'$ has order $q$, being scalar of exponent $q$. Matrices for representatives of the cosets of $Z(R_0)$ are linearly independent, since they have distinct conjugation weights under $R_0$. They also span the endomorphism algebra by absolute irreducibility. Thus the symplectic space $F=R_0/Z(R_0)$ has order $e^2$ and $e=q^a$ for some $a\ge1$. The group $T$ fixes the scalar center pointwise. Its action on $F$ is faithful, since automorphisms trivial on the center and its quotient embed in the $q$-group $\operatorname{Hom}(F,Z(R_0))$. Hence $T\le\mathrm{Sp}_{2a}(q)$.

Let $f$ be least positive with $q^f\equiv\pm1\pmod p$, and set $s=q^f$. When $T\ne1$, we have $u=\lfloor a/f\rfloor\ge1$. The symplectic order formula gives
\[
 |T|\le\prod_{j=1}^a(q^{2j}-1)_p
       =(s^2-1)_p^u (u!)_p\le (s+1)^u p^{(u-1)/(p-1)}. \tag{2}
\]
Here $d_p$ denotes the $p$-part of a positive integer $d$ and $v_p(d)=\log_p(d_p)$. Indeed $p\mid q^{2j}-1$ precisely when $f\mid j$, and $(s^{2j}-1)_p=(s^2-1)_p j_p$ by the lifting-the-exponent formula. Moreover $(s^2-1)_p\le s+1$ since $p$ is odd, and $v_p(u!)\le (u-1)/(p-1)$ by Legendre's formula.

Each cycle of moved types contributes at least $e(1-1/p)\ge e/2$ to the rank per type, since one projection determines a fixed vector on that cycle. On a fixed type where $b$ acts nontrivially on the group image, replace $b$ by a power inducing an automorphism of order $p$ on $F$, which cannot increase the rank since a vector fixed by $b$ is fixed by every power of $b$.

The inverse images $R_1,R_2$ of the nondegenerate summands in $F=[F,b]\perp C_F(b)$ commute and generate $R_0$. Thus the restriction to $R_1$ is isotypic, and over the algebraic closure $b$ acts on it as $g\otimes h$ on $U_1\otimes E$, with $g$ a type intertwiner on the irreducible $R_1$-module $U_1$. The induced automorphism of $R_0$ has order $p$ by faithfulness on $F$, so $g^p$ is scalar; rescale the factors to have $g^p=1$.

Write $n=\dim U_1\ge2$. Since $Z(R_1)=Z(R_0)$, the matrix-line argument identifies the $n^2$ matrix lines with $[F,b]$. Conjugation by $g$ fixes just the identity line, and all other cycles have length $p$. If $c_j$ counts Jordan blocks of $g$ of size at least $j$, then
\[
 c_1^2+\frac{(n-c_1)^2}{p-1}
 \le\sum_{j=1}^p c_j^2\le1+\frac{n^2-1}{p},
\]
where $\sum c_j^2$ is the dimension of the commuting algebra by counting maps between blocks. Hence $c_1\le1+(n-1)/p$, and integrality gives $c_1\le n/2$ for $n\ge2$ and $p\ge3$. Each Jordan block of $g$ contributes at most $\dim E$ to the fixed space of $g\otimes h$, since the corresponding intertwining map from the dual block to $E$ is determined by one vector. Thus the fixed space of $b$ has dimension at most half the isotypic dimension.

If $T=1$, every element with $t(b)=0$ moves all $l$ types. The first sum in (1), including the factor $1/|C|$, is at most $(l-1)3^{-l/3}<1$ for $l=1,3$ or $l\ge5$.

If $T\ne1$ and $(p,q)\ne(3,2)$, write $w=(s^2-1)_p$. We have $w\le p^{s/4}$: for $p\ge5$, $s\ge4$ and $w\le s+1\le5^{s/4}$; for $p=3$, $s=q\ge5$ and $w\le(s+1)/2\le3^{s/4}$. Both numerical inequalities follow by induction on $s$. By (2),
\[
 \log_p|T|\le us/4+(u-1)/2\le s^u/4\le e/4,
\]
since $s^u\ge us+2(u-1)$ for $s\ge4$. As $\log_p l\le(l-1)/2$ and $e\ge4$, we have $l|T|\le p^{le/4}$. For $t(b)=0$ the rank is at least $le/2$, and at most $(l|T|-1)|C|$ elements contribute. This proves the first inequality in (1). When $T=1$ and $l=1$ there are no terms; otherwise a moved cycle has length at least $p$ and contributes at least $(p-1)e\ge2$. When $T\ne1$ we have $le/2\ge2$. Thus each summand of the second sum in (1) is at most one third of the corresponding summand of the first.

\medskip\noindent
\textbf{Affine consequence.} Let $P$ be a tower $p$-group and let $P\rtimes B$ act on a set $Pw$ transitively under $P$. The $P'$-orbits form an affine space with translation space $V=P/P'P_w$. Indeed $P'P_w$ is normal and the quotient acts regularly. Suppose that the induced linear action of $B$ on $V$ is as above, with the indicated $R$ and $\lambda$, and that $(p,q)\ne(3,2)$ or $T=1$. Then
\[
 \min_{x\in P}|B_{xw}|\le |C|. \tag{3}
\]
In case of equality $C$ fixes $Pw$ pointwise.

To prove this, consider a uniform point of the affine space. The probability that $b$ fixes it is at most $p^{-r(b)}$. Use the core $C_0$ and the preceding identities for $t(b)$.
If $0<t(b)<l$, write $j=l-t(b)$. For $T=1$ all $j$ remaining types move, so $j\ge p$, and the cycle bound gives $(1+j)p^{-r(b)}\le (1+j)3^{-2j/3}\le4/9$, since the consecutive ratio is at most $(5/4)3^{-2/3}<1$ for $j\ge3$. For $T\ne1$ the rank is at least $2j$, since $e\ge4$. Thus $(1+j)p^{-r(b)}\le (1+j)3^{-2j}\le2/9$, since the consecutive ratio is at most $(3/2)/9<1$ for $j\ge1$. Since $l/t(b)\le 1+j$, the total contribution of these elements to the mean stabilizer order is at most $4(|C|-|C_0|)/9$.

Let $K_0$ be the kernel of $C_0$ on the affine space. Each element of $C_0\setminus K_0$ fixes at most a third of its points. Together with (1), the preceding estimates bound the mean by
\[
 |K_0|+(|C_0|-|K_0|)/3+4(|C|-|C_0|)/9+|C|/3
 \le (5|K_0|+7|C|)/9 .
\]
If $K_0<C$, then $|K_0|\le |C|/3$ and some point, hence any lift, has stabilizer of order less than $|C|$.

Otherwise $K_0=C=C_0$, so $C$ acts trivially on the affine space. By (1), more than two thirds of the affine points have stabilizer exactly $C$ by the union bound over the nonidentity cosets of $C$. This proves (3). In the equality case every lift of each such point is fixed by $C$. Consequently each $b\in C$ fixes more than two thirds of $Pw$, since all $P'$-orbits have the same size.

Fix $b\in C$ and replace $P$ by its permutation image on $Pw$. This group still has class at most two. Choose a point $w_0$ fixed by $b$, and write $D=P_{w_0}$, so $D\cap Z(P)=1$ by faithfulness and transitivity. Define $d(x)=x^{-1}b(x)$ and $X=\{x\in P:d(x)\in D\}$. Since $x\in X$ precisely when $b$ fixes $xw_0$, we have $|X|>2|P|/3$. For $x\in X$ there are more than $|P|/3$ elements $y\in X$ with $xy\in X$. Since
\[
 d(xy)=d(x)[d(x),y]d(y),
\]
we have $[d(x),y]\in D\cap Z(P)=1$ for these $y$. Thus $C_P(d(x))=P$, as $p$ is odd, and $d(x)=1$. Hence $X\subseteq C_P(b)$, which forces $C_P(b)=P$. As $b$ fixes $w_0$, it fixes $Pw$ pointwise.\qed

A binary or ternary space is a vector space over $\mathbb F_2$ or $\mathbb F_3$, respectively. The affine estimate remains valid for $(p,q)=(3,2)$, although (1) need not hold.

\begin{lemma}\label{aff}
For $(p,q)=(3,2)$ the inequality (3) holds. If $\lambda$ is linear, its equality conclusion and both inequalities in (1) hold as well. 
\end{lemma}

\begin{proof}
If $T=1$, the preceding rank and affine estimates apply without change, proving the lemma in this case. In particular we may assume $T\ne1$. Then $e=2^a$ with $a\ge1$ and
\[
 |T|\le |\mathrm{Sp}_{2a}(2)|_3=3^a(a!)_3\le3^{(3a-1)/2}.
\]
The order formula follows by taking the $3$-parts of $4^i-1$, for $1\le i\le a$.

For $t(b)>0$, the rank is at least $j=l-t(b)$, so $3^{-r(b)}\le t(b)/l$ (since $l/t(b)\le1+j\le3^j$). These elements contribute at most $|C|$ to the mean stabilizer order. For $t(b)=0$, counting the moved cycles and the nontrivial fixed-type actions gives rank at least $le/2$. The contribution divided by $|C|$ is at most
\[
 (l|T|-1)3^{-l2^{a-1}}\le l3^{(3a-1)/2-l2^{a-1}}
 \le 3^{(3a-1)/2-2^{a-1}}\le\sqrt{3}.
\]
Here $l\le3^{l-1}$ and the last exponent has its maximum at $a=2$. Thus the mean is less than $3|C|$. Since stabilizer orders are powers of three, some point has stabilizer of order at most $|C|$, and so does any lift. This proves (3).
\end{proof}

The following observation will be used in both descent arguments. Suppose $A$ acts on $R$ and compatibly on an $R$-module $U$ over a field of characteristic prime to $|R|$, with $C_U(A)=0$. On extending scalars to a splitting field, the stabilizer $D=A_\rho$ of any absolute $R$-type $\rho$ has zero fixed space on the isotypic component $U_\rho$: otherwise summing the translates of a nonzero fixed vector over distinct isotypic components gives a nonzero $A$-fixed vector.

\begin{lemma}\label{trace}
Under the preceding hypotheses, suppose $R$ is a tower $p$-group and $A$ is a $p$-group. Let $\rho$ be a nonlinear absolute type occurring in $U$. If $K\unlhd D=A_\rho$ satisfies $[R,K]\le\ker\rho$ and $C_{U_\rho}(K)\ne0$, then
\[
 1\le\sum_{1\ne b\in D/K}p^{-\operatorname{rank}_{F_\rho}(b-1)/2}.
\]
\end{lemma}

\begin{proof}
The nonzero space $E=C_{U_\rho}(K)$ is $R$-invariant since $K$ acts trivially on $R/\ker\rho$, and $D$-invariant by normality. Let $\chi$ be its Brauer character on $D/K$. Since the characteristic is prime to $|D/K|$, the Brauer character has an ordinary counterpart with the same irreducible multiplicities \cite[Theorem 15.13]{Is}. Its average is the multiplicity of the trivial module, namely $\dim C_E(D/K)=0$ by the preceding observation.

As an $R$-module, $E$ is isotypic, say of multiplicity $m$. By the matrix-line argument above, the weight spaces of $R$ on $\operatorname{End}(E)$ have dimension $m^2$ and are permuted by $D/K$ as the elements of $F_\rho$. For $b\in D/K$ the Brauer trace on $\operatorname{End}(E)$ is $|\chi(b)|^2$. Since $b$ has order prime to the characteristic, on each cycle of length $l>1$ of weight spaces the eigenvalues occur in full sets of $l$th roots of eigenvalues of $b^l$, whose complex lifts sum to zero. The fixed weight spaces contribute at most $m^2$ each, so
\[
 |\chi(b)|^2\le m^2|C_{F_\rho}(b)|,\qquad
 \frac{|\chi(b)|}{\chi(1)}\le p^{-\operatorname{rank}_{F_\rho}(b-1)/2},
\]
since $\chi(1)^2=m^2|F_\rho|$.
Summing for $b\ne1$ proves the assertion since the average of $\chi$ is zero.
\end{proof}

\section{Descent between consecutive $q$-levels}\label{sec:descent}

Assume the hypotheses of Theorem~\ref{two}. The tower primes alternate between $p$ and $q$. On every $q$-level the Sylow $p$-subgroup of the operator group has no nonzero fixed vector on $W_j^*$ by Section~\ref{sec:tower}. For the rest of this section, $A$ denotes only this Sylow $p$-subgroup. For each nonzero vector $v\in W_j^*$ define the stabilizer exponent
\[
 t_j(v)=\min_{y\in J_j}\log_p|A_{yv}|.
\]
Let $j=i+1\ge3$ be a $q$-level, $0\ne v\in W_j^*$, $P=P_i$ and $Q=P_{i-1}$. Choose a $P$-type $\theta$ occurring in $v$. If $\theta$ is linear, write $u$ for its functional and choose a $Q$-type $\eta$ in the span of $Qu$. Otherwise choose a $Q$-type $\eta$ on $F_\theta$. We prove that $t_{i-1}(m)>t_j(v)$ for some nonzero $m\in W_{i-1}^*$ if $(p,q)\ne(3,2)$ or $\eta$ is linear. The first part of the argument also gives a weak comparison in the exceptional case, which will be used in Section~\ref{sec:exception}.

\medskip\noindent\textbf{Stabilizers of cosets and characters.}
Write $Z=Q'$. The choices of $\eta$ above are nontrivial. For any nontrivial absolute $Q$-type $\eta$ in characteristic $p$, choose $m$ as follows. For linear $\eta$ take its functional. Otherwise $i\ge3$ since $P_1$ is elementary abelian. Write $L=P_{i-2}$ and set $M=F_\eta\le(Q/Z)^*$ via the commutator pairing. The group $L$ acts symplectically on $M$ since it centralizes $Z$. Choose an absolute $L$-type $\xi$ on $M$. It is nontrivial since $C_{W_{i-1}^*}(L)=0$. Choose $m\ne0$ over $\mathbb F_q$ in the sum of the isotypic components for the Frobenius conjugates of $\xi$. Conjugating the chosen type and vector by an element of $J_{i-1}$ gives the corresponding choices for the conjugate data, since $J_{i-1}$ normalizes the image of $L$ on $W_{i-1}$.

Let $S\le A$, $N\le Q$ an $S$-invariant subgroup and $\lambda$ any constituent of $\eta|_N$. Let $C=C_S[\lambda]$. If $(p,q)\ne(3,2)$ or $\eta$ is linear, we claim that some left coset $zN$ satisfies
\[
 C_{zN}\le C_\eta\cap C_m . \tag{*}
\]
Two finite $C$-sets are isomorphic if their fixed-point counts agree for every subgroup of $C$. To see this, consider a stabilizer maximal under inclusion among point stabilizers. Its fixed-point count determines the number of orbits having that stabilizer up to conjugacy, since on each such orbit the number of fixed points is its index in its normalizer. Remove these orbits and repeat. Thus a linear $C$-module in characteristic prime to $|C|$ and its dual are isomorphic as $C$-sets, by complete reducibility on every subgroup. The same holds for an affine space over the dual: averaging gives a fixed point, which serves as the origin.
The map from the left cosets $Q/N$ to $Q/NZ$ has fibres on which $Z/(Z\cap N)$ acts regularly. Each fibre has $q$-power size, so its stabilizer in $C$ fixes a point. Choose one point in each $C$-orbit of the quotient and a lift fixed by its stabilizer. These lifts extend to a $C$-equivariant section, yielding a $C$-set isomorphism
\[
 Q/N\simeq Z/(Z\cap N)\times Q/NZ .
\]
Both factors are elementary abelian modules. We may split further under the stabilizer of a chosen coordinate.

The following character matching works without the restriction in $(*)$. Write $\mu$ and $\nu$ for the scalar characters of $\eta$ on $Z$ and $Z_\eta$, respectively. The restriction of $\mu$ to $Z\cap N$ is $C$-invariant. Its extensions to $Z$ form an affine space over $(Z/(Z\cap N))^*$, so the first coordinate can have stabilizer $C_\mu$. This group normalizes $Z_\eta$, the preimage of the radical of the pairing determined by $\mu$. The restriction of $\nu$ to $Z(N\cap Z_\eta)$ is $C_\mu$-invariant, since on $N\cap Z_\eta$ it is the scalar character of $\lambda$. Its extensions form an affine space over $(Z_\eta N/ZN)^*$, even if $Q$ has exponent four. Split off $Z_\eta N/ZN$ from $Q/NZ$ as a $C_\mu$-module and choose this coordinate with stabilizer $(C_\mu)_\nu=C_\eta=H$. Indeed the Brauer character of $\eta$ is determined by $\nu$: it is $\eta(1)\nu$ on $Z_\eta$ (with roots of unity lifted to $\mathbb C$) and zero elsewhere, since each nonscalar element of the image is conjugate to a nontrivial scalar multiple of itself.

The remaining factor is $V=M/Y$, where $M=F_\eta$ and $Y=NZ_\eta/Z_\eta$. Thus every stabilizer $H_x$ for $x\in V$ occurs as a coset stabilizer $C_{zN}$. If $\eta$ is linear, then $V=0$ and $H$ fixes $m=\eta$, proving $(*)$. Otherwise write $R=Y\cap Y^\perp$. Then $H$ acts trivially on $Y/R$, since the commutator pairing of $\lambda$ on $N$ is the restriction of that of $\eta$, and $[N,H]\le\ker\lambda$. The form embeds $R$ in $V^*$, and by semisimplicity
\[
 M\simeq V\oplus R\oplus(Y/R).
\]
In particular $V$ and $M$ have the same kernel on $H$.

To finish proving $(*)$ we may now assume $(p,q)\ne(3,2)$. If the order $d$ of $q$ modulo $p$ is even, we show that the image of $H$ on $V$ has a regular orbit. Write $n_0=\dim V$, $r=\lfloor n_0/d\rfloor$, and $p^b=(q^d-1)_p$. The subgroup of $\mathrm{GL}_{n_0}(q)$ formed by independent multipliers of order dividing $p^b$ on $r$ copies of $\mathbb F_{q^d}$, permuted by a Sylow $p$-subgroup of the symmetric group on $r$ letters, fixes the remaining dimensions. Its order is $p^{br+v_p(r!)}$. It is a Sylow $p$-subgroup, since $p\mid q^j-1$ exactly when $d\mid j$, and $v_p(q^{di}-1)=b+v_p(i)$. The case $r=0$ has trivial image.

There are at least two multiplier orbits on nonzero entries: $p^b$ divides $q^{d/2}+1$ and $q^{d/2}\ge4$ outside $(p,q)=(3,2)$. Label two such orbits by two colors. The permutation part has a regular two-coloring, as follows. On a block of size $p^a$, a Sylow $p$-subgroup is the iterated wreath product of $a$ cyclic groups of order $p$. The assertion for one letter is immediate. For the induction, color one of its $p$ subblocks by a regular coloring and all the others by the reversed coloring. The two colorings have different color counts, since the subblock has odd size. A nonidentity cyclic permutation of the subblocks therefore cannot preserve this coloring, even after permutations within subblocks. With the subblocks fixed, regularity on each forces the identity. If $r=\sum_a r_ap^a$ is the base-$p$ expansion, the product of these wreath products on $r_a$ disjoint blocks of size $p^a$ has order $p^{v_p(r!)}$ and is Sylow. Apply the coloring on each block. Choosing nonzero entries in the prescribed color orbits now gives a regular vector: its stabilizer must fix the coloring and then each multiplier is trivial. By Sylow conjugacy the image of $H$ also has a regular vector. Its stabilizer in $H$ acts trivially on $V$, hence on $M$, and fixes $m$.

If $d$ is odd, let $X$ be the sum over the orbit of $\xi$ under $H$ and Frobenius of the full isotypic components in $M$, descended to $\mathbb F_q$. The dual orbit is disjoint. Indeed the two actions commute and have odd order on types: the order of $q$ modulo a power of $p$ is $d$ times a power of $p$. The faithful image of $L$ in the nontrivial type $\xi$ has nontrivial scalar center of odd order, so $\xi$ is not self-dual. Duality commutes with both actions; a group element carrying $\xi$ to its dual would interchange them and have even order on their pair. Thus the symplectic pairing identifies the sum of the components in the dual orbit with $X^*$, giving $X\oplus X^*\le M$. Let $X_0$ be an $H$-complement of the fixed space in $X$. As $Y/R$ is fixed by $H$ and $R$ embeds in $V^*$, the sum of the nontrivial simple summands of $M$ embeds in $V\oplus V^*$. It follows that
\[
 X_0\oplus X_0^*\longrightarrow V\oplus V^*
\]
is an embedding of $H$-modules by complete reducibility. For each pair of nonisomorphic dual simple modules the total multiplicity in $X_0$ is therefore at most the total multiplicity in $V$. The same holds for self-dual simples. Replacing individual simple summands by their duals, which preserves their isomorphism type as $H$-sets, gives an $H$-set embedding of $X_0$ into $V$. The projection of $m$ to $X_0$ has stabilizer $H_m$. This proves $(*)$.

\medskip\noindent\textbf{Application to the tower.}
Write $k=t_j(v)$ and $U=U(v)=(P/P'P_v)^*$. The types $\theta,\eta$ and the vector $m$ are chosen for the original $v$ and then held fixed. To bound $t_{i-1}(m)$ we must prove $|A_{ym}|>p^k$ for every $y\in J_{i-1}$.

Fix an arbitrary such $y$. Replace the chosen data by their images under $y$ (including $v$) and use the same notation for those images. Since $J_{i-1}\le J_j$, every subsequent $J_j$-translate of this $v$ still has stabilizer order at least $p^k$. Let $S=A_{Q\cdot U}$, the stabilizer of the orbit of subspaces. This orbit has an $S$-fixed member by coprime action. Translate $v$ by a lift of an element of $Q$ so that $U$ is this member and translate $\theta$ accordingly. This additional translation leaves the equivalence class $\eta$ unchanged, since it is inner on $Q$; it does not change $m$. Let $N=Q_U$. Choose a constituent $\lambda$ of $\eta|_N$ such that $\lambda$ or its dual occurs in $U$ as an $N$-module. Indeed, for linear $\theta$ we have $u\in U$ and the projection onto the chosen $Q$-component is nonzero on $u$. Otherwise $U\cap F_\theta$ contains its perpendicular in $F_\theta$. Indeed $P_v$ fixes the nonzero $\theta$-projection of $v$, so its commutators lie in the kernel of the central character of $\theta$. Its image in the symplectic quotient is therefore totally isotropic, and $U\cap F_\theta$ is the perpendicular of that image. The $Q$-span of $U\cap F_\theta$ projects nontrivially onto the $\eta$- or dual component, since otherwise its perpendicular, a totally isotropic space, would contain the nondegenerate sum of those components. The corresponding projection is nonzero already on the generating subspace. Restrict it to $N$ and use semisimplicity. Let $C=C_S[\lambda]$.

For any $z\in Q$ and lift $\widehat z\in S_{i-1}$, let $w=\widehat z v$ and $B=A_{Pw}$. Then $B\le S_{zN}$ since $U(w)=zU$ is constant on $Pw$. The $P'$-orbits in $Pw$ have translation space $(zU)^*$, on which $zNz^{-1}$ induces a group normalized by $B$. For the conjugate of $\lambda$ on this group (or its dual), the subgroup of $B$ acting trivially on the corresponding group image is $B\cap C$. Indeed, for $b\in B$ use conjugation by $z^{-1}$ to identify its action on $zNz^{-1}$ with an automorphism of $N$. The two actions of $b$ on $N$ differ by conjugation by $z^{-1}b(z)\in N$. Since $\ker\lambda$ is normal in $N$, either both automorphisms preserve it or neither does. If one induces the identity on $N/\ker\lambda$, the other induces an inner automorphism of this $q$-group. As both automorphisms have $p$-power order, this inner automorphism is trivial. Passing to the image on $(zU)^*$ does not affect this calculation: the kernel on the whole space lies in the kernel of the conjugate type, and duality preserves that kernel.

For $x\in P$, the stabilizer $A_{xw}$ is contained in $B$ and has order at least $p^k$, since $xw$ is a $J_j$-translate of $v$. Hence (3) and Lemma~\ref{aff} give
\[
 p^k\le |B\cap C|\le |C_{zN}|\qquad(z\in Q).
\tag{3a}
\]
Suppose now that $(p,q)\ne(3,2)$ or $\eta$ is linear, and choose $zN$ by $(*)$. Then
\[
 p^k\le |B\cap C|\le |C_{zN}|\le |A_\eta\cap A_m|\le |A_m|.
\]
If $\eta$ is linear, so is $\lambda$, and Lemma~\ref{aff} gives the equality conclusion of (3) also when $(p,q)=(3,2)$.
If $|A_m|=p^k$, the equality statement in (3) gives that $H=A_m=B\cap C$ fixes $Pw$ pointwise. This holds for \emph{every} lift $\widehat z$, since $zU$ is independent of the lift. We derive a contradiction in each case.

\medskip\noindent\textbf{The equality case when $\theta$ is linear.}
Write $u_1=zu$ for the translated functional occurring in $w$. Then $H$ fixes $u_1$. Let $D=A_{Q u_1}$. Choose a $D$-fixed element $u_0$ of this orbit and let $N_0=Q_{u_0}$. The trivial type of $N_0$ occurs in $\eta|_{N_0}$, since $u_0$ has nonzero projection onto the $\eta$-component. Apply $(*)$ with $S=D$, $N=N_0$, $\lambda=1$. This gives $u_2\in Q u_1$ with $H_2=A_{u_2}\le H$, since each point stabilizer is contained in $D$.

Let $R$ be the group induced by $S_{i-1}$ on the pair $W_i^*,W_j^*$. It is a $p'$-group by Section~\ref{sec:tower}. The elements of $R$ taking $u_1$ to $u_2$ form a nonempty coset of a stabilizer, of size prime to $p$. Since $H_2$ fixes both vectors, this coset is $H_2$-invariant and contains an $H_2$-fixed element $c$. As $H_2$ also fixes $w$, it fixes $cw$ and in particular its nonzero $u_2$-projection. This contradicts the observation preceding Lemma~\ref{trace}, since $H_2=A_{u_2}$.

\medskip\noindent\textbf{The equality case when $\theta$ is nonlinear.}
Use $\theta$ now for its translate occurring in $w$ and write $D=A_\theta$, $E=F_\theta$. Since $H$ fixes $Pw$ pointwise, $[P,H]$ acts trivially on the span of $Pw$, in which $\theta$ occurs. Thus $H\le D$ acts trivially on $P/\ker\theta$ and fixes a nonzero vector on the $\theta$-component. Conversely, the kernel of $D$ on $E$ centralizes the group image of $\eta$, so it fixes $m$ and lies in $H$. Hence $H$ is the kernel of $D$ on $E$ and in particular is normal in $D$. Lemma~\ref{trace}, applied to $W_j^*$ with $R=P$ and $K=H$, gives
\[
 1\le\sum_{1\ne b\in D/H}p^{-\operatorname{rank}_E(b-1)/2}.
\]
The group $D/H$ acts compatibly on the image of $Q$ on $E$, so the first inequality in (1), valid also for linear $\eta$ by Lemma~\ref{aff}, gives a contradiction with $B=D/H$, $V=E$ and $\lambda=\eta$: here $C=1$ since an element centralizing the group image of $\eta$ fixes $m$ and hence lifts into $H$.

We have proved $|A_{ym}|>p^k$ for the arbitrary $y$ and the original $m$. Taking the minimum over $J_{i-1}$ proves the strict comparison for the indicated choices of $\eta$. When $(p,q)\ne(3,2)$ it applies at every $q$-level $j\ge3$. Since every nonzero vector at a $q$-level has proper stabilizer, the number of $q$-levels is then at most $n_p$. There is at most one more $p$-level than $q$-levels. This proves the first case of Theorem~\ref{two}.\qed

\section{Stabilizers on binary symplectic spaces}\label{sec:binary}

To treat the exceptional pair $(3,2)$, we need a stabilizer estimate on a binary quotient of a symplectic space. The two modules are related by the following rank inequality.
 
\begin{lemma}\label{comparison}
Let $H$ be a $3$-group acting on a binary symplectic space $M$ by isometries and compatibly on a tower $3$-group $L$ acting symplectically on $M$. Let $V$ be a binary $H$-module satisfying
\[
 \operatorname{rank}_M(b-1)\le 2\operatorname{rank}_V(b-1)\qquad(b\in H).
 \tag{4}
\]
Choose a nontrivial absolute $L$-type $\xi$ on $M$ and write $S=H_\xi$, $d=\xi(1)=3^a$. Let $K\le S$ contain the kernel of $S$ on $F_\xi$ and satisfy $[S:K]\le 2a$ if $a>0$. For $a=0$ take $K=S$. Then
\[
 \min_{v\in V}|H_v|\le |K|,
\]
and equality implies that $K$ acts trivially on $M$.
\end{lemma}
\begin{proof} Write $l=[H:S]$, $f=[S:K]$, and let $r(b)=\operatorname{rank}_V(b-1)$. The mean stabilizer
order on $V$ is $\sum_{b\in H}2^{-r(b)}$. Let $t(b)$ be the number
of fixed points of $b$ on the $H$-orbit of $\xi$, and write $j=l-t(b)$.
The dual orbit also occurs in $M$ and is disjoint from the first.
In fact $\xi$ is nontrivial and is distinct from its dual by the
nontrivial odd-order scalar center of its image. An element taking
$\xi$ to its dual would have even order. Counting the moved cycles
on both orbits gives $r(b)\ge 2dj/3$. By averaging over conjugates
of $S$,
\[
  \sum_{b\in H\setminus S}2^{-r(b)}
   =\sum_{b\in H}\frac{j}{l}2^{-r(b)},
  \qquad \sum_{b\in H}\frac{t(b)}{l}=|S|.
\]
We claim that
\[
  \sum_{b\in H\setminus S}2^{-r(b)}\le 2^{1-2d}|S|.
\]
This is immediate for $l=1$, and for $l=3$ each element outside $S$ moves all three types. Suppose $l\ge9$. The nontrivial cycles have lengths divisible by three, so both $j$ and $t(b)$ are divisible by three. If both are positive, then
\[
 \frac{j}{t(b)}2^{-r(b)}
 \le \frac{j}{3}2^{-2dj/3}\le 2^{-2d}.
\]
These elements contribute at most $2^{-2d}|S|$ to the sum. There are at most $(l-1)|S|$ elements with $t(b)=0$, whose contribution is at most
$(l-1)2^{-2dl/3}|S|\le 8\cdot 2^{-6d}|S|<2^{-2d}|S|$.
The claim follows, with equality possible only for $l=3$. For $K=S$ this bounds the contribution outside $K$ by $|K|/2$, since $d\ge1$.

If $K<S$, then $a\ge2$ since $f$ is a power of three. For $b\in S\setminus K$ let $g$ denote its matrix on the $\xi$-component. Since $b$ acts nontrivially on $F_\xi$, some $x$ in the image of $L$ has $g^{-1}g^x$ nonscalar. This commutator has order three and is conjugate to a nontrivial scalar multiple of itself, so its three eigenvalues have equal multiplicity. Hence
\[
 2\operatorname{rank}(g-1)\ge\operatorname{rank}(g^x-g)
 =\tfrac23\dim M_\xi\ge 2d/3.
\]
Applying this also to the dual gives $r(b)\ge d/3$ by (4). Consequently
\[
 \frac{1}{|K|}\sum_{b\in H\setminus K}2^{-r(b)}
 \le (f-1)2^{-d/3}+2f\,2^{-2d}
 \le (2a-1)2^{-3^{a-1}}+4a\,2^{-2\cdot3^a}<\tfrac12 .
\]
Both terms decrease for $a\ge2$, and at $a=2$ their sum is $3/8+8/2^{18}$.

Thus the mean stabilizer order is at most $3|K|/2$,
which proves the weak inequality since the orders are powers of
three. If $K$ acts nontrivially on $V$, its kernel has index at least three, and each element outside the kernel has rank at least two after subtraction of the identity (an odd-order operator has no nontrivial one-dimensional binary constituent). Thus its contribution is at most $|K|/2$ and the mean is at most $|K|$. If $K<H$, the zero vector has stabilizer of order greater than $|K|$, so some vector has stabilizer strictly smaller. If $K=H$, any moved vector suffices. Thus equality forces $K$ to act trivially on $V$ and hence on $M$ by (4).
\end{proof}

\section{The exceptional pair $(3,2)$}\label{sec:exception}

Suppose $G$ and the nilpotent operator group are $\{2,3\}$-groups. Construct the tower for the full operator group. In this section $A$ denotes its Sylow $3$-subgroup alone, of order $3^{n_3}$. Thus $C_{W_j^*}(A)=0$ at every binary level. At a ternary level we make no such assumption. For either characteristic, define the stabilizer exponent by
\[
 t_j(v)=\min_{y\in J_j}\log_3|A_{yv}|\qquad(0\ne v\in W_j^*).
\]
If $j>1$, then $t_j(v)\le n_3-1$. For a ternary level, equality $t_j(v)=n_3$ would mean that $A$ fixes $P_{j-1}v$ pointwise and hence centralizes the image of $P_{j-1}$ on its span. But $[P_{j-1},A]=P_{j-1}$ by the binary fixed-space condition and coprime action on the Frattini quotient. This contradicts $C_{W_j^*}(P_{j-1})=0$.

We shall prove that for every $j\ge7$ and $0\ne v\in W_j^*$ there is an earlier level $s$ and a vector $u$ such that
\[
 j-6\le s<j,\qquad 0\ne u\in W_s^*,\qquad t_s(u)>t_j(v).
 \tag{5}
\]
Both characteristics must be considered because passing from a ternary level to a binary one may give only a weak inequality.

\subsection{Reduction to a binary quotient}
Fix $0\ne v\in W_j^*$, with $j\ge6$, and write $k=t_j(v)$. Let $b$ be the preceding binary level, so $b=j-2$ if $j$ is binary and $b=j-1$ otherwise. Write $Q=P_b$. If $j$ is binary, choose $\theta$ and a $Q$-type $\eta$ as in Section~\ref{sec:descent}, with $P=P_{b+1}$. If $\eta$ is linear, the strict comparison in that section gives $t_b(\eta)>k$, identifying $\eta$ with its functional. We may therefore assume $\eta$ is nonlinear for a binary starting level. If $j$ is ternary, choose a $Q$-type $\eta$ occurring in $v$.

For each $y\in J_b$, the following construction applies to the images of the original data under $y$; within the construction we use the same notation for those images. Since $J_b\le J_j$, the lower bound $3^k$ for stabilizer orders remains valid on their $J_j$-orbit. We claim that in both cases there are $S\le A$, an $S$-invariant $N\le Q$ and a constituent $\lambda$ of $\eta|_N$ such that, for $C=C_S[\lambda]$ (with underlying group $N$),
\[
             |C_{zN}|\ge3^k\qquad(z\in Q). \tag{6}
\]
In the binary case this is precisely the affine construction and (3a) in Section~\ref{sec:descent}.

In the ternary case take $S=A_{Qv}$ and choose an $S$-fixed member $v_0$ of $Qv$ by orbit counting. The nonzero $\eta$-projection of $v_0$ is fixed by $N=Q_{v_0}$, so $\lambda=1_N$ is available. Then $C=S$ and $C_{zN}=A_{zv_0}$, proving (6).

Use the first two coordinate choices in Section~\ref{sec:descent}. They leave $H=C_\eta$ and the remaining coordinate
\[
 M=F_\eta=Q/Z_\eta,\qquad Y=NZ_\eta/Z_\eta,\qquad V=M/Y .
\]
By (6) and the realization of every $H_x$ as a coset stabilizer,
\[
                  \min_{x\in V}|H_x|\ge3^k. \tag{7}
\]
For linear $\eta$ (now only at a ternary starting level), $V=0$ and (7) yields $|A_\eta|\ge3^k$ for every translate, so $t_b(\eta)\ge k$. Otherwise, the decomposition in Section~\ref{sec:descent} gives (4). The auxiliary subgroups $S,N,C,H$ and quotient $V$ may depend on $y$; for each translate we have (7) and (4).

\subsection{Choosing the earlier vector}

Return to the original $\eta$, before any translation. Let $M=F_\eta$ and $L=P_{b-1}$, and choose an absolute $L$-type $\xi$ on $M$. Write $\xi(1)=3^a$. We choose a nonzero $m\in W_s^*$, with $b-3\le s\le b-1$, for these original data. Each type chosen below is nontrivial, since the symplectic quotient on which it occurs embeds in the dual of the corresponding Frattini quotient, where the preceding tower group has zero fixed space.

If $\xi$ is linear, take $m=\xi$. Otherwise choose a $P_{b-2}$-type $\zeta$ on $F_\xi$ and write $\zeta(1)=2^c$. For linear $\zeta$ take $m=\zeta$. If $c>0$, choose a $P_{b-3}$-type $\nu$ of degree $e$ on $F_\zeta$. Take $m=\nu$ if $e=1$, and any nonzero $m\in F_\nu\le W_{b-3}^*$ otherwise.

For $a>0$ write $l=[A_\xi:(A_\xi)_\zeta]$. We claim that
\[
 l\le 2a/2^c,\qquad
 |(A_\xi)_\zeta m|\le\max\{1,c,c^2/3\}.                          \tag{8}
\]
The $l$ distinct conjugate types of degree $2^c$ occur in the $2a$-dimensional space $F_\xi$, giving the first inequality. For $c=0$ the stabilizer of $\zeta$ fixes its functional $m$. For $c>0$, the $2c$-dimensional binary symplectic space $F_\zeta$ has its nontrivial types of the ternary group $P_{b-3}$ in distinct dual pairs. In fact each nontrivial type differs from its dual by the scalar-center argument of Section~\ref{sec:descent}. The orbit of $\nu$ under $(A_\xi)_\zeta$ is disjoint from the dual orbit, since duality commutes with the action and a $3$-group cannot interchange a type and its dual. If this orbit has length $u$, then $2ue\le2c$. For $e=1$ the stabilizer of $\nu$ fixes $m$, giving an orbit of size at most $c$. Otherwise $0\ne m\in F_\nu$, a space of order $e^2$. The orbit of $m$ under the stabilizer of $\nu$ has size a power of three strictly less than $e^2$, hence at most $e^2/3$. Multiplying by $u\le c/e$ gives at most $ce/3\le c^2/3$. This proves (8). Since $\max\{1,c,c^2/3\}\le2^c$, we obtain
\[
                        |A_\xi m|\le 2a\qquad(a>0).              \tag{9}
\]

\subsection{Strict increase of the stabilizer}

With the earlier level $s$, the types and $m$ now fixed, let $y\in J_s$ be arbitrary. Translate $v$, all chosen types and $m$ by $y$, retaining the notation. This is possible since $y$ normalizes all the sections from $s$ onwards. Since $J_s\le J_b$, the construction of (7) applies to these data. Its additional $Q$-translations preserve the type $\eta$ and act trivially on $Q/Z_\eta$, so they do not require a new choice of the earlier vector or types. The constituent and orbit counts proving (8)--(9) apply to the translated types and vector, using their actual stabilizers in $A$. Thus (7) and, when $a>0$, (8)--(9) hold together, with the auxiliary subgroups formed anew for this $y$.

Take $S=H_\xi$ and $K=S\cap A_m$. For $a=0$ we have $K=S$. For $a>0$ the kernel of $A_\xi$ on $F_\xi$ fixes $m$. Indeed it centralizes the image of $P_{b-2}$ there, hence acts trivially on $P_{b-2}/\ker\zeta$ and on $F_\zeta$. Repeating this argument along the chosen sequence gives the assertion. By (9), $[S:K]\le2a$ in this case. Lemma~\ref{comparison} and (7) give
\[
                 3^k\le\min_{x\in V}|H_x|\le |K|\le|A_m|.
\]
Suppose $|A_m|=3^k$. Then $K=A_m$ acts trivially on $M$. In particular it acts trivially on $L/\ker\xi$ and fixes the nonzero $\xi$-component of $M$ pointwise. For linear $\xi$ this contradicts the orbit sum preceding Lemma~\ref{trace}, since $K=A_\xi$ and $C_{W_b^*}(A)=0$.

Thus $a>0$. We have shown that $K$ is precisely the kernel of $A_\xi$ on $F_\xi$. Write $D=A_\xi/K$. Applying Lemma~\ref{trace} to $W_b^*$ gives
\[
              1\le\sum_{1\ne g\in D}3^{-\operatorname{rank}_{F_\xi}(g-1)/2}.
\]
Since $K=A_m$, the order of $D_\zeta$ equals the orbit length in (8). Every nonidentity element of $D$ acts nontrivially on the group image of each conjugate type it stabilizes: an element centralizing the image of $\zeta$ fixes $m$ by the same argument as above, and the kernels for conjugate types are conjugate. If $c=0$, then $D_\zeta=1$ and the cycle estimate bounds the sum by $(l-1)3^{-l/3}<1$.

For $c>0$, (8) gives $|D_\zeta|\le3^{2^{c-2}}$: this is immediate for $c=1,2$, and for $c\ge3$ it follows from $2^c\le3^{2^{c-2}}$. Since $l\le3^{(l-1)/2}$, we obtain $|D|\le3^{l2^{c-2}}$. The half-degree estimate of Section~\ref{sec:estimates} gives rank at least $l2^{c-1}$, so the sum is at most $(|D|-1)3^{-l2^{c-2}}<1$. This contradiction shows $|A_{ym}|>3^k$ for every $y\in J_s$ and the original $m$. Taking the minimum gives $t_s(m)>k$.

Starting at a binary level $j\ge6$, the strict comparison reaches a level $s\ge j-5\ge1$. At a ternary level $j\ge7$, either it reaches $s\ge j-4$, or the weak step goes to the binary level $j-1\ge6$, where the strict comparison applies. This proves (5). Since $t_j(v)\le n_3-1$ for $2\le j\le7$ and $t_1(v)\le n_3$, induction using (5) gives
\[
                  t_j(v)\le n_3-\left\lceil (j-1)/6\right\rceil.
\]
Since $t_h(v)\ge0$, we have $h(G)\le6n_3+1$, completing the proof of Theorem~\ref{two}.\qed

\section{Hall subgroups and the quadratic bound}\label{sec:hall}

\begin{proof}[Proof of Theorem~\ref{main}]
Here $A$ again denotes the full nilpotent group of operators. Following Jabara \cite[proof of Theorem 1.1]{J}, we estimate the Fitting heights of invariant Hall subgroups by removing coprime Sylow subgroups of operators.

We use Turull's coprime estimate \cite[Corollary 3.2]{T}. If a Hall subgroup $D$ of $A$ acts coprimely on an invariant subgroup $H$ of $G$, then
\[
 h(H)\le 2\Omega(|D|)+h(C_H(D)).
\]
If the action is not faithful, apply the estimate to the image of $D$. The complementary Hall subgroup of $A$ acts fixed-point-freely on $C_H(D)$. Thus $h(G)\le2n$ for $m=0$. For $m=1$ with common prime $p$, first take $D=A_{p'}$. The $p$-group $A_p$ acts fixed-point-freely on $C_G(D)$, whose order is consequently prime to $p$ by orbit counting. The same estimate applied a second time gives $h(G)\le 2n$. This proves the required bound for $m\le1$ (if $n=0$, then $G=1$).

Suppose $m\ge2$ and write $\sigma=\pi(A)\cap\pi(G)$ and $n_\sigma=\sum_{p\in\sigma}n_p$. The coprime estimate gives $h(G)\le 2(n-n_\sigma)+h(C_G(A_{\sigma'}))$. For induction we allow primes absent from the centralizer.

Let the prime divisors under consideration be partitioned into $b\ge2$ parts. Each part is either a singleton $\{p\}$ associated with a nontrivial $p$-group of operators of order $p^{n_p}$, or a set associated with the trivial operator group. There is at most one part of the latter kind, and it may be empty. Denote the operator group associated with the $i$th part by $B_i$, their direct product by $B$, and write $s_i=\Omega(|B_i|)$ and $s=\sum_i s_i$. Suppose $B$ acts fixed-point-freely on $X$ and the parts cover $\pi(X)$. They are allowed to contain primes absent from $\pi(X)$.

Associate $\beta_{ij}$ with each pair of parts $i,j$: take $2n_p-1$ for an operator prime $p$ paired with the part with trivial operators, and $n_p+n_q$ for two odd operator primes $p,q$. For the pair $2,p$ take $2n_p$, adding $4n_3$ only if $p=3$ and $n_2\ge2$.

We claim that
\[
 h(X)-1\le 2(b-2)s+\sum_{i<j}\beta_{ij}. \tag{10}
\]
For $b=2$ and two nontrivial operator groups, Theorem~\ref{two} gives (10), since $2\min(n_p,n_q)\le n_p+n_q$ and $2\le2n_p$. If one part has trivial operators, the single $p$-group acts fixed-point-freely, hence coprimely by orbit counting, giving (10).

For $b\ge3$, take a $B$-invariant Hall subgroup $X_i$ for the union of the parts other than $i$. The operators $B_i$ act coprimely on $X_i$. On $C_{X_i}(B_i)$ the remaining operators act fixed-point-freely. By Turull's estimate and the induction hypothesis,
\[
 h(X_i)-1\le2s_i+2(b-3)(s-s_i)
        +\sum_{\substack{j<k\\ j,k\ne i}}\beta_{jk}.
\]
If a part misses $\pi(X)$, then $X_i=X$ for that $i$ and (10) follows from $2s_i+2(b-3)(s-s_i)\le2(b-2)s$ and the nonnegativity of the pair coefficients. Otherwise all parts meet $\pi(X)$, so $b\le|\pi(X)|$ and the complementary prime sets $\pi(X_i)$ are distinct proper subsets with $\pi(X_i)\cup\pi(X_j)=\pi(X)$ for $i\ne j$. This is a $b$-cover of $\pi(X)$ in the sense of \cite{BJ}. Since $b\ge3$, \cite[Proposition 3.1]{BJ} gives
\[
 (b-2)(h(X)-1)\le\sum_i(h(X_i)-1).
\]
Each $\beta_{jk}$ occurs $b-2$ times in this sum, and
\[
 2s+2(b-3)(b-1)s=2(b-2)^2s.
\]
This proves (10).

Apply (10) to $C_G(A_{\sigma'})$ with the $m$ singleton parts corresponding to $\sigma$ and the part $\pi(G)\setminus\sigma$ with trivial operators, with $b=m+1$ and $s=n_\sigma$. For $p,q\in\sigma$, denote the coefficient for the corresponding pair by $\beta_{pq}$. Combining (10) with the coprime estimate gives
\[
 h(G)\le 2(n-n_\sigma)+2mn_\sigma-m+1+\sum_{\substack{p<q\\p,q\in\sigma}}\beta_{pq}.
\]
Let $\delta=4n_3$ if $2,3\in\sigma$ and $n_2\ge2$, and let $\delta=0$ otherwise. The sum of the pair weights $\beta_{pq}$ is $(m-1)n_\sigma$ if $2\notin\sigma$ and $m(n_\sigma-n_2)+\delta$ otherwise. In both cases it is at most $m(n_\sigma-1)+\delta$, since $n_\sigma\ge m$ and $n_2\ge1$ when $2\in\sigma$.
Consequently
\[
 h(G)\le 2(n-n_\sigma)+m(3n_\sigma-2)+1+\delta\le 3mn-2m+1+\delta.
\]
To obtain the uniform bound, observe that if $\delta>0$, then
\[
 n_\sigma-m=\sum_{p\in\sigma}(n_p-1)\ge (n_2-1)+(n_3-1)\ge n_3.
\]
Since $n_\sigma\ge3$ whenever $\delta>0$, we have $\delta\le(3n_\sigma-2)(n_\sigma-m)$ in all cases. Hence
\[
 h(G)\le 2(n-n_\sigma)+3n_\sigma^2-2n_\sigma+1\le3n^2-2n+1.\qedhere
\]
\end{proof}

\begin{proof}[Proof of Theorem~\ref{carter}]
We follow the argument of \cite[Theorem 8.5]{Dade} and induct on $r$. If $H=1$, self-normalization gives $G=1$. Otherwise let $i$ be least with $H\cap F_i(G)\ne1$. The group $H$ acts fixed-point-freely on $F_{i-1}(G)$, since $C_G(H)\le H$ and $H\cap F_{i-1}(G)=1$. Since $F(N)=N\cap F(G)$ for normal $N$, we have $h(F_{i-1}(G))=i-1$. Theorem~\ref{main} therefore gives $i-1\le3r^2-2r+1$. The image of $H$ in $G/F_i(G)$ is a Carter subgroup by Carter conjugacy, and has composition length at most $r-1$. By induction,
\[
 h(G)=i+h(G/F_i(G))\le\sum_{j=1}^r(3j^2-2j+2)
 =r^3+\frac{r^2+3r}{2}.\qedhere
\]
\end{proof}

\section*{Acknowledgments}
OpenAI's ChatGPT and other AI tools were used for mathematical exploration and editorial assistance. The authors are responsible for the contents of the paper.


\begin{thebibliography}{99}
\bibitem{BellH} S. D. Bell and B. Hartley, A note on fixed-point-free actions of finite groups, \emph{Quart. J. Math. Oxford Ser. (2)} \textbf{41} (1990), 127--130.
\bibitem{BHsol} V. V. Belyaev and B. Hartley, Centralizers of finite nilpotent subgroups in locally finite groups, \emph{Algebra Logic} \textbf{35} (1996), 217--228.
\bibitem{BJ} G. Busetto and E. Jabara, The Fitting length of finite soluble groups I. Hall subgroups, \emph{Arch. Math. (Basel)} \textbf{106} (2016), 409--416.
\bibitem{Carter} R. W. Carter, Nilpotent self-normalizing subgroups of soluble groups, \emph{Math. Z.} \textbf{75} (1961), 136--139.
\bibitem{Dade} E. C. Dade, Carter subgroups and Fitting heights of finite solvable groups, \emph{Illinois J. Math.} \textbf{13} (1969), 449--514.
\bibitem{EG08} G. Ercan and \.{I}. \c{S}. G\"ulo\u glu, Fixed point free action on groups of odd order, \emph{J. Algebra} \textbf{320} (2008), 426--436.
\bibitem{EG24} G. Ercan and \.{I}. \c{S}. G\"ulo\u glu, Noncoprime action of a cyclic group, \emph{J. Algebra} \textbf{643} (2024), 1--10.
\bibitem{EG25} G. Ercan and \.{I}. \c{S}. G\"ulo\u glu, Corrigendum to \textquotedblleft Noncoprime action of a cyclic group\textquotedblright\ [J. Algebra 643 (2024) 1--10], \emph{J. Algebra} \textbf{678} (2025), 390--391.
\bibitem{Esp} A. Espuelas, A noncoprime Shult type theorem, \emph{Math. Z.} \textbf{196} (1987), 323--329.
\bibitem{HR} B. Hartley and A. Rae, Finite $p$-groups acting on $p$-soluble groups, \emph{Bull. London Math. Soc.} \textbf{5} (1973), 197--198.
\bibitem{Is} I. M. Isaacs, Character Theory of Finite Groups, Academic Press, New York, 1976.
\bibitem{J} E. Jabara, The Fitting length of finite soluble groups II. Fixed-point-free automorphisms, \emph{J. Algebra} \textbf{487} (2017), 161--172.
\bibitem{KN} E. I. Khukhro and V. D. Mazurov (eds.), The Kourovka Notebook: Unsolved Problems in Group Theory, 21st ed., 2026, Problem 18.102.
\bibitem{KS} M. Kuzucuo\u glu and P. Shumyatsky, On local finiteness of periodic residually finite groups, \emph{Proc. Edinb. Math. Soc. (2)} \textbf{45} (2002), 717--721.
\bibitem{Rob} D. J. S. Robinson, A Course in the Theory of Groups, 2nd ed., Graduate Texts in Mathematics 80, Springer, New York, 1996.
\bibitem{Th} J. G. Thompson, Automorphisms of solvable groups, \emph{J. Algebra} \textbf{1} (1964), 259--267.
\bibitem{T} A. Turull, Fitting height of groups and of fixed points, \emph{J. Algebra} \textbf{86} (1984), 555--566.
\bibitem{T95} A. Turull, Character theory and length problems, in \emph{Finite and Locally Finite Groups} (Istanbul, 1994), NATO Adv. Sci. Inst. Ser. C Math. Phys. Sci., vol. 471, Kluwer, Dordrecht, 1995, pp. 377--400.
\bibitem{TY} A. Turull and Y. Yang, Coprime automorphisms and the Fitting height of a finite soluble group, \mbox{arXiv:2612.40255v1} (2026).
\end{thebibliography}
\end{document}